\documentclass[11pt,leqno]{amsart}
\usepackage[T1]{fontenc}
\usepackage{lmodern,amsmath,amssymb,amsthm,mathtools,amscd,needspace}
\usepackage[expansion=false]{microtype}
\usepackage[letterpaper,textwidth=6.18in,textheight=9.21in,centering,
            headheight=14pt,headsep=14pt]{geometry}
\usepackage[hidelinks]{hyperref}
\hypersetup{pdftitle={On the stable rank of C*-algebras of real rank zero},
 pdfauthor={Qingnan An, Guihua Gong, Zhichao Liu},
 pdfsubject={Stable rank, real rank zero and cancellation of projections}}
\newtheorem{main}{Theorem}

\newtheorem{lemma}{Lemma}[section]
\newtheorem{prop}[lemma]{Proposition}
\numberwithin{equation}{section}
\newcommand{\C}{\mathbb C}
\newcommand{\Z}{\mathbb Z}
\newcommand{\N}{\mathbb N}
\newcommand{\ii}{\mathrm i}
\newcommand{\eps}{\varepsilon}
\newcommand{\one}{\mathbf 1}
\newcommand{\K}{\mathcal K}
\newcommand{\nsub}{\not\precsim}
\newcommand{\Ord}{\mathcal R}
\newcommand{\Fh}{\mathcal F}
\newcommand{\D}{\mathcal D}
\newcommand{\J}{\mathcal J}
\newcommand{\OO}{\mathcal O}
\newcommand{\mvn}[1]{[#1]_{\mathrm{MvN}}}
\DeclareMathOperator{\rr}{rr}
\DeclareMathOperator{\Lg}{Lg}
\DeclareMathOperator{\sr}{sr}
\DeclareMathOperator{\GL}{GL}
\DeclareMathOperator{\dist}{dist}
\DeclareMathOperator{\diag}{diag}
\DeclareMathOperator{\rank}{rank}
\DeclareMathOperator{\ran}{ran}
\newcommand{\U}{\mathcal U}
\allowdisplaybreaks[1]
\title[Stable rank of simple $C^*$-algebras of real rank zero]
{On the stable rank of simple $C^*$-algebras of real rank zero}
\author{Qingnan An}
\address{School of Mathematics and Statistics, Northeast Normal
University, Changchun, 130024, China}
\email{qingnanan1024@outlook.com}
\author{Guihua Gong}
\address{School of Mathematics, Shanghai University of Finance and
Economics, Shanghai, 200433, China}
\email{ghgong@gmail.com}
\author{Zhichao Liu}
\address{School of Mathematical Sciences, Dalian University of Technology,
Dalian, 116024, China}
\email{lzc.12@outlook.com}
\date{}
\begin{document}
\begin{abstract}
We construct a simple, separable, unital, nuclear, stably finite
$C^*$-algebra of real rank zero and stable rank two. It contains
a decreasing sequence of corners of stable ranks $2,3,4,\ldots$,
each with inequivalent projections $e,f$ satisfying
$e\oplus e\sim e\oplus f\sim f\oplus f$.
\end{abstract}
\maketitle
\markboth{Qingnan An, Guihua Gong and Zhichao Liu}%
{On the stable rank of $C^*$-algebras of real rank zero}

\section{Introduction}

Villadsen \cite{Vi} constructed simple, separable, unital,
approximately homogeneous $C^*$-algebras of every stable rank
$n=2,3,\ldots,\infty$. His examples have positive real rank.
R{\o}rdam \cite[p.~197]{Ro} asked whether a finite simple
$C^*$-algebra of real rank zero can have stable rank greater
than one. Blackadar \cite[\S6.4]{Bl} asked whether every stably
finite simple unital $C^*$-algebra has cancellation of projections.
Here cancellation means that $e\oplus g\sim f\oplus g$ implies
$e\sim f$ for projections over the algebra, where $\sim$ denotes
Murray--von Neumann equivalence. For algebras of real rank zero,
cancellation is equivalent to stable rank one
\cite[Corollary~6.5.7]{Bl}, \cite[Theorem~2.6]{BP}.

Nonsimple examples of real rank zero and stable rank two were
given by Putnam (see \cite[p.~606]{LR}), Goodearl
\cite[Theorem~3.1]{Go} and Lin and Osaka \cite[\S5]{LO}.
We write $\rr$ for real rank and $\sr$ for topological stable rank.

\begin{main}\label{thm:A}
There is a simple, separable, unital, nuclear, stably finite
$C^*$-algebra $A$ with
$$
                    \rr(A)=0\quad\text{and}\quad\sr(A)=2 .
$$
\end{main}

The algebra $A$ answers R{\o}rdam's question affirmatively
and Blackadar's question negatively. The next theorem shows
that every larger finite stable rank occurs in a corner of $A$.

\begin{main}\label{thm:B}
Let $A$ be a simple unital $C^*$-algebra of real rank zero with
$2\le r=\sr(A)<\infty$. There are projections in $A$ such that
$$
     1_A=p_r>p_{r+1}>p_{r+2}>\cdots,\qquad
     \sr(p_jAp_j)=j\quad(j\ge r).
$$
Each $p_jAp_j$ contains nonzero inequivalent projections $e,f$
such that
$$
                  e\oplus e\sim e\oplus f\sim f\oplus f .
$$
\end{main}

A $C^*$-algebra is \emph{separative} if the two equivalences
in Theorem~\ref{thm:B} imply $e\sim f$ for projections over
the algebra \cite{AGOR}. It has \emph{weak cancellation} if
projections in the algebra are equivalent whenever they
generate the same ideal $J$ and have the same class in $K_0(J)$.
It has \emph{stable weak cancellation} if this holds in all
matrix algebras \cite[\S2.3]{BPweak}.

Schafhauser, Tikuisis and White \cite[Problem~LX(1)]{STW} ask
whether real rank zero implies weak cancellation.
Ara, Goodearl, O'Meara and Raphael \cite[p.~271]{AGOR} ask
whether it implies separativity. Our examples answer both questions
negatively. Indeed, the projections $e,f$ in Theorem~\ref{thm:B}
are full by simplicity and $e\oplus e\sim e\oplus f$ gives
$[e]=[f]$ in $K_0(p_jAp_j)$. Then each corner fails weak
cancellation and hence stable weak cancellation.

\Needspace{6\baselineskip}
The construction starts with the ordered matrix quotient
of our companion paper \cite{Comp}. In Section~\ref{sec:coeff},
we use the complexification of the tautological line bundle over
$\mathbb{RP}^2$ to construct a projection \mbox{$q\sim1-q$} such that no
finite sum of consecutive translates of $q$ under a shift
$\gamma$ contains a copy of the unit. In
Section~\ref{sec:odometer} we combine $\gamma^2$ with an
odometer and write $u$ for the implementing unitary.
Compression to finite intervals gives two approximation
results. The element $1-q+quq$ remains at distance one from
the invertibles after adjoining certain diagonal summands.
For a self-adjoint element, adjoining a suitable zero summand
allows approximation by invertible self-adjoint elements.

In Section~\ref{sec:lift} we realize the crossed product as
a quotient of a residually finite-dimensional algebra $L$
of stable rank at most two. Starting with $L$, we construct
$A$ in Section~\ref{sec:limit} as a simple inductive limit.
The finite-dimensional summands in the connecting maps give
real rank zero while preserving the distance estimate for a
lift of $1-q+quq$.

Ara, Goodearl, Nielsen, O'Meara, Pardo and Perera
\cite[Theorem~6.4]{AGN} obtained a trichotomy for the stable
ranks of elements in simple conical refinement monoids.
In Section~\ref{sec:corners} we work with subprojections of the
given unit. Warfield's cancellation theorem produces a corner
of higher stable rank, and Rieffel's matrix formula gives
every intermediate rank.

\section{The coefficient algebra}\label{sec:coeff}

For a unital $C^*$-algebra $E$, write $\U(E)$ for its unitary
group and $\GL_0(E)$ for the identity component of its invertible
group $\GL(E)$. Recall that $\rr(E)=0$ means that invertible
self-adjoint elements are dense in $E_{\rm sa}$ \cite{BP}.
The stable rank $\sr(E)$ is the least $k$ for which
$$
   \Lg_k(E)=\{x\in M_{k,1}(E):x^*x\in\GL(E)\}
$$
is dense in $M_{k,1}(E)$, and is infinite if there is no such
$k$ \cite{Ri}. In particular, $\sr(E)=1$ if and only if
$\GL(E)$ is dense in $E$ \cite[Proposition~3.1]{Ri}.

For projections over $E$, write $p\precsim q$ if $v^*v=p$
and $vv^*\le q$ for a rectangular matrix $v$ over $E$, and
$p\sim q$ if one can take $vv^*=q$. Write $p^{\oplus k}$ for
the direct sum of $k$ copies of $p$. A projection is full if
it generates the algebra as a closed ideal. The algebra $E$
is stably finite if no projection over $E$ is equivalent to a
proper subprojection of itself.

\begin{prop}\label{coeff}
There exist a separable unital nuclear $C^*$-algebra $D$ of
real rank zero and stable rank one, an automorphism $\gamma$
of $D$ and a projection $q\in D$ such that
\begin{equation}\label{orbit}
     q\sim 1_D-q,\qquad
     1_D\nsub\bigoplus_{j=0}^{\ell-1}\gamma^j(q)
                    \quad(\ell\ge1).
\end{equation}
Moreover, $D$ has no nonzero finite-dimensional representations.
\end{prop}

\begin{proof}
Take $Y=\mathbb{RP}^2$, $X=Y^{\N\times\Z}$ and $N_s=2\cdot3^s$
for $s\ge0$. Denote the coordinate maps by $x_{i,j}$,
$i\ge1$, $j\in\Z$.

Write $T\in\Fh_h$ if the rectangular matrix $T$ factors over
$C(X)$ through $C(X)^h$. In $\prod_s M_{N_s}(C(X))$ let
$\Ord$ be the norm closure of the families $T=(T_s)$ for which
some $h$ satisfies
$$
 T_s=\begin{pmatrix} T_{11}&T_{12}\\ T_{21}&T_{22}\end{pmatrix},
 \qquad T_{12},T_{21}\in\Fh_h
$$
at every cut after the first $i$ positions, $1\le i<N_s$,
uniformly in $s$. Such families form a unital $*$-algebra,
since the bounds for two families add under block addition
and multiplication. Set
$$
 \J=\overline{\{T\in\Ord:\text{ for some }h,\ T_s\in\Fh_h
                    \text{ for all }s\}},\qquad \D=\Ord/\J .
$$
The set $\J$ is a closed two-sided ideal of $\Ord$ containing
all finitely supported families. It is proper, since matrices
factoring through a fixed number of columns have distance at
least one from the unit for all sufficiently large $s$.
After reindexing the factors of $X$, we obtain from
\cite[Proposition~6.1, p.~22]{Comp} that $\D$ is nuclear,
$\rr(\D)=0$ and $\sr(\D)=1$.

Let $\sigma\colon X\to X$ be the homeomorphism determined by
$x_{i,j}\circ\sigma=x_{i,j+1}$. Entrywise composition
with $\sigma$ preserves $\Ord$ and $\J$ and induces an
automorphism $\gamma$ of $\D$.

For $x=(x_0,x_1,x_2)\in S^2$ set
$$
 V(x)=\begin{pmatrix}
 x_0 &-x_1+\ii x_2\\ x_1+\ii x_2&x_0
 \end{pmatrix}=\begin{pmatrix}z(x)&w(x)\end{pmatrix},
 \qquad b([x])=z(x)z(x)^* .
$$
The columns of $V(x)$ are odd and orthonormal. Then $b$ represents
the complexification of the tautological line bundle over $Y$, and
$v([x])=z(x)w(x)^*$ satisfies $v^*v=1-b$ and $vv^*=b$.
Let $q\in\D$ be the image of
$$
         q_s=\diag\{b(x_{1,0}),\ldots,b(x_{3^s,0})\}.
$$
Replacing $b$ by $v$ gives an equivalence $1-q\sim q$.
Indeed, a cut splits at most one $2\times2$ block, so both
families belong to $\Ord$ with $h=1$.

Suppose that $1_{\D}\precsim\bigoplus_{j=0}^{\ell-1}\gamma^j(q)$.
Lift an implementing column to $M_{\ell,1}(\Ord)$ and multiply it
on the left by the family of projections
$T_s=\bigoplus_{j=0}^{\ell-1}(q_s\circ\sigma^j)$. The resulting column
$Z$ satisfies $1-Z^*Z\in\J$. For some fixed $a$ there are
continuous matrices $A_s,B_s$, with $B_s$ having $a$ rows, such
that
$$
                \|1-Z_s^*Z_s-A_sB_s\|<1/2\qquad(s\ge0).
$$
It follows that $\ker Z_s\cap\ker B_s=0$ in every fibre. Choose $s$ with
$N_s>a$ and restrict to the product of the $r=\ell\,3^s$ factors
indexed by $1\le i\le3^s$, $0\le j<\ell$, fixing the remaining
coordinates. Since $T_s Z_s=Z_s$, the column $\binom{Z_s}{B_s}$ gives a bundle embedding
$$
        \theta^{N_s}\lhook\joinrel\longrightarrow
        \left(\bigoplus_{j=0}^{\ell-1}\bigoplus_{i=1}^{3^s}
                      \lambda_{i,j}\right)\oplus\theta^a ,
$$
where $\theta^a$ is the trivial complex bundle of rank $a$
and $\lambda_{i,j}$ is given by $b(x_{i,j})$. In particular
$r+a\ge N_s$.

Let $t_{i,j}$ be the degree-one generator on the corresponding
factor with coefficients in $\mathbb F_2$. As a real bundle
$\lambda_{i,j}$ is the sum of two copies of
the tautological real line bundle. Its total Stiefel--Whitney
class is $(1+t_{i,j})^2=1+t_{i,j}^2$. Since $H^*(Y;\mathbb F_2)=\mathbb F_2[t]/(t^3)$,
the Whitney product formula and the K\"unneth formula give
$$
             w_{2r}\left(\bigoplus_{j,i}\lambda_{i,j}
                             \oplus\theta^a\right)
                     =\prod_{j,i}t_{i,j}^2\ne0
$$
for the underlying real bundle \cite[\S4]{MS}. The orthogonal
complement of $\theta^{N_s}$
has the same total Stiefel--Whitney class as the target bundle.
Its real rank is $2(r+a-N_s)<2r$, so its $2r$-th class
vanishes, a contradiction.

For $k\ge1$, repeat each matrix in $M_{3^k}$ diagonally
$2\cdot3^{s-k}$ times at coordinate $s\ge k$ and take zero
at earlier coordinates. Each cut splits at most one block
of size $3^k$. Since $\J$ contains all finitely supported
families, this gives a unital embedding $M_{3^k}\to\D$.

Let $D_1$ be the $C^*$-subalgebra of $\D$ generated by these
matrix algebras, $q$, the partial isometry implementing $1-q\sim q$
and their images under $\gamma^m$, $m\in\Z$. Given $D_n$,
choose sequences of invertibles in $\D$ approximating a
countable dense subset of $D_n$ and of self-adjoint invertibles
approximating a countable dense subset of $(D_n)_{\rm sa}$.
By nuclearity, applied to successive finite subsets of a
dense sequence in $D_n$, there are completely positive
contractions
$$
         \D\xrightarrow{\psi_k} M_{l_k}
                    \xrightarrow{\phi_k}\D,\qquad
         \phi_k\psi_k(a)\longrightarrow a\quad(a\in D_n).
$$
Let $D_{n+1}$ be generated by $D_n$, the chosen approximants,
the ranges of the $\phi_k$ and the images of these sets under
$\gamma^m$ for all $m\in\Z$. Then $D_{n+1}$ is separable
and invariant under $\gamma^{\pm1}$.

Set $D=\overline{\bigcup_nD_n}$. Spectral permanence gives
$\rr(D)=0$ and $\sr(D)=1$. Since $\phi_k(M_{l_k})\subset D$,
the restrictions $\psi_k|_D$ give completely positive
approximations on each $D_n$, hence on $D$ by density.
Then $D$ is nuclear \cite{BO}. The equivalence in \eqref{orbit}
holds in $D_1$ and the noncomparison holds even in $\D$.
For every finite-dimensional representation $\pi$ of $D$,
the rank of $\pi(1_D)$ is divisible by $3^k$ for every $k$.
Hence, $\pi=0$.
\end{proof}

In Section~\ref{sec:odometer} we use the following observation to
deform invertibles within a corner. All paths are norm continuous.

\begin{lemma}\label{reduce}
Let $f$ be a nonzero projection in a unital $C^*$-algebra $E$
and let $x\in\GL(E)$. In either of the following cases there
is a path in $\GL(E)$ from $x$ to $v+1-f$ for some $v\in\U(fEf)$.
\begin{enumerate}
\item[(i)] $1-f\precsim f$ and $fxf\in\GL(fEf)$.
\item[(ii)] $f$ is full, $\rr(E)=0$ and $\sr(E)=1$.
\end{enumerate}
\end{lemma}

\begin{proof}
If $f=1$, both assertions follow by polar decomposition.
For (i), take $g=1-f$ and write
$$
 x=\begin{pmatrix}a&b\\c&d\end{pmatrix}
  =\begin{pmatrix}f&0\\ca^{-1}&g\end{pmatrix}
   \begin{pmatrix}a&0\\0&d-ca^{-1}b\end{pmatrix}
   \begin{pmatrix}f&a^{-1}b\\0&g\end{pmatrix}.
$$
Here $a=fxf$. Since the outer factors and $x$ are invertible,
$z=d-ca^{-1}b$ is invertible in $gEg$.
Scaling the off-diagonal entries in the outer factors to zero
joins $x$ to $(a+g)(f+z)$. Choose $w\in E$ with $w^*w=g$ and
$ww^*\le f$. Conjugating the second factor by
$\exp(t(w-w^*))$, $0\le t\le\pi/2$, carries it to
$1-ww^*+wzw^*$. The product now equals $g$ plus an invertible
in $fEf$. Polar decomposition proves (i).

For (ii), fullness gives $1-f\precsim f^{\oplus m}$ for some
$m$. By Zhang's Riesz decomposition theorem
\cite[Theorem~1.1]{Zh} in a matrix algebra over $E$,
write $1-f=g_1+\cdots+g_l$ with
orthogonal projections $g_i\precsim f$. Set $p_0=1$ and
$p_i=p_{i-1}-g_i$. Given an invertible in $p_{i-1}Ep_{i-1}$,
perturb its $p_i$-compression to an invertible in $p_iEp_i$,
which has stable rank one. The perturbation can be taken
small enough that the line segment stays invertible in
$p_{i-1}Ep_{i-1}$. Since $g_i\precsim f\le p_i$, part (i)
applies in that corner. Repeating this argument and adjoining
$1-p_{i-1}$ to each path gives the assertion, since $p_l=f$.
\end{proof}

\section{The odometer crossed product}\label{sec:odometer}

Let $D,\gamma$ and $q$ be as in Proposition~\ref{coeff}. We
take $\alpha=\gamma^2$. The $\alpha$-orbits of $q$ and
$\gamma(q)$ give the even and odd terms of the $\gamma$-orbit
of $q$. Then \eqref{orbit} gives
\begin{equation}\label{paired}
         1_D\nsub\bigoplus_{j=0}^{\ell-1}
                     \alpha^j(q\oplus\gamma(q))\qquad(\ell\ge1).
\end{equation}
On the group of dyadic integers
$\Omega=\varprojlim_\ell\Z/2^\ell\Z$ consider the translation
$t\mapsto t+1$. Set
$$
 B=C(\Omega,D)\rtimes_\beta\Z,\qquad
                  \beta(f)(t)=\alpha^{-1}(f(t-1)),
$$
and let $u$ be the unitary satisfying $ufu^*=\beta(f)$.
We regard $D$ as the constant functions. The algebra $C(\Omega,D)$
is an increasing limit of finite direct sums of copies of $D$.
Then $\sr(C(\Omega,D))=1$ by \cite[Theorem~5.1]{Ri}.
Since $\Z$ is amenable, $B$ is
separable, unital and nuclear \cite{BO}.

The regular representation at zero on the Hilbert $D$-module
 $\ell^2(\Z,D)$ is given by
$$
         (f\xi)(j)=\alpha^j(f(j))\xi(j),\qquad
         (u\xi)(j)=\xi(j-1).
$$
For $y\in B$ the $(j,j)$ entry is $\alpha^j(E(y)(j))$,
where $E$ is the faithful conditional expectation onto
$C(\Omega,D)$. If $x$ acts as zero, apply this formula to
$y=x^*x$. Since $\Z$ is dense in $\Omega$, we obtain
$E(x^*x)=0$ and so $x=0$.

To obtain an element of $B$ whose distance to the invertibles
is preserved by the connecting maps of Section~\ref{sec:limit},
we extend $quq$ by the identity on $1_D-q$.

\begin{lemma}\label{distance}
Let $a=1_D-q+quq$ and let $r\in M_l(D)$ be a projection with
$r\precsim\gamma(q)$ over $D$. Set $R=1_D\oplus r$. For every contraction
$b\in rM_l(D)r$,
$$
             \dist\big(a\oplus b,\GL(RM_{l+1}(B)R)\big)=1 .
$$
\end{lemma}

\begin{proof}
Set $f=q\oplus r$, $g=R-f$ and $z=quq\oplus b$.
Relative to $f,g$ we have $a\oplus b=\diag\{z,g\}$.
Suppose there is an invertible
$$
       Y=\begin{pmatrix}y&c\\d&h\end{pmatrix}
          \in RM_{l+1}(B)R,\qquad
       \delta=\|Y-\diag\{z,g\}\|<1 .
$$
Since $\|h-g\|<1$, $h$ is invertible in the $g$-corner.
Take $w=-h^{-1}d$. The Schur complement $y_0=y+cw$ is
invertible in the $f$-corner. Moreover,
$$
 \big(Y-\diag\{z,g\}\big)\begin{pmatrix}f\\w\end{pmatrix}
                  =\begin{pmatrix}y_0-z\\-w\end{pmatrix},
 \qquad
 (y_0-z)^*(y_0-z)+w^*w\le\delta^2(f+w^*w).
$$
Then $\|y_0-z\|\le\delta<1$.

Set $s=1+2l$ and $P=R\oplus r$. Adjoin a zero block of size
$l$ to $f,z,y_0$. In $PM_s(B)P$ consider
$$
   V=u\oplus
    \begin{pmatrix}
       b&(r-bb^*)^{1/2}\\
       (r-b^*b)^{1/2}&-b^*
    \end{pmatrix}.
$$
Since $b(r-b^*b)^{1/2}=(r-bb^*)^{1/2}b$, $V$ is unitary.
We have $fVf=z$ and $P-f\sim f$ by \eqref{orbit}.
The line segment from $V$ to $V+y_0-z$ consists of invertibles
in the $P$-corner, and its endpoint has compression $y_0$ to
$f$. By Lemma~\ref{reduce}(i) this endpoint is joined to
$v+P-f$ for some $v\in\U(fM_s(B)f)$. Taking unitary parts
and adjoining $1_s-P$ gives a continuous path $W_\tau$ of
unitaries in $M_s(B)$ with
$$
       W_0=V+1_s-P,\qquad W_1=v+1_s-f .
$$

On $\ell^2(\Z,D^s)$ let $p_-$ project onto the negative sites
and set $p_\tau=W_\tau p_-W_\tau^*$. The commutator of a
Laurent polynomial with $p_-$ has finite matrix support.
Approximating $W_\tau$ by such polynomials shows that
$p_\tau-p_-=[W_\tau,p_-]W_\tau^*$ is a norm limit of
matrices of finite support. If $b_m$ projects onto the sites
$[-m,m)$ and $z_\tau=b_m p_\tau b_m$, then $[b_m,p_-]=0$
gives
$$
 \|z_\tau-z_\tau^2\|
 =\|(1-b_m)p_\tau b_m\|^2
 \le\|(1-b_m)(p_\tau-p_-)\|^2\longrightarrow0
$$
uniformly in $\tau$ by norm compactness of the family
$\{p_\tau-p_-:0\le\tau\le1\}$. Fix $m$ with this
bound less than $1/4$. The spectra of the $z_\tau$ avoid
$1/2$, so $a_\tau=\one_{[1/2,1]}(z_\tau)$ is a continuous
path of projections in $M_{2ms}(D)$.

On the first coordinate $W_0$ shifts the negative sites one
step to the right. Its remaining block belongs to $M_{2l}(D)$
and commutes with the projection onto the negative sites.
Then $a_0=z_0\sim b_m p_-\oplus1_D$. At the other endpoint,
$f$ commutes with $p_-$ and $W_1$ acts identically on $1_s-f$.
Consequently
$$
             p_1=(1_s-f)p_-+fp_1f\le p_-+(1-p_-)f .
$$
The right-hand side commutes with $b_m$. Its compression
dominates $a_1$ and has entries $\alpha^j(f)$ at the sites
$0\le j<m$. Since $a_0\sim a_1$,
$$
    b_m p_-\oplus1_D\precsim b_m p_-\oplus
                              \bigoplus_{j=0}^{m-1}\alpha^j(f).
$$
Stable rank one of $D$ permits cancellation of $b_m p_-$
\cite[Proposition~6.5.1]{Bl}. We obtain
$$
  1_D\precsim\bigoplus_{j=0}^{m-1}\alpha^j(f)
     \precsim\bigoplus_{j=0}^{m-1}\alpha^j(q\oplus\gamma(q)),
$$
contrary to \eqref{paired}. Since $\|a\oplus b\|\le1$ and
$\eps R$ is invertible in the $R$-corner for every $\eps>0$,
the distance is exactly one.
\end{proof}

\Needspace{5\baselineskip}
For a power of two $N$ set $\chi_j=\one_{j+N\Omega}$ for
$0\le j<N$. The map
$$
 M_N(D)\longrightarrow B,\qquad
 (a_{ij})\longmapsto
       \sum_{0\le i,j<N}u^i(\chi_0a_{ij})u^{-j}
$$
identifies $M_N(D)$ with a unital subalgebra $F_N$ of $B$.
Indeed, in the above representation its image is block diagonal
with block $\alpha^{hN}((a_{ij}))$ on $[hN,(h+1)N)$, $h\in\Z$.
A constant $a\in D$ has initial block
$\diag\{\alpha^j(a):0\le j<N\}$, so $D\subset F_N$.
Conjugation by $u^{-N}$ applies $\alpha^N$ to the initial
block, whence $u^{-N}F_Nu^N=F_N$.

In Section~\ref{sec:limit} a finite-dimensional representation
will supply the zero summand in the next lemma. We use this
summand to construct approximants in the identity component
of the invertible group of a corner of $M_{t+1}(F_N)$.

\begin{lemma}\label{addzero}
Let $P\in M_t(D)$ and $e\in D$ be projections with $e$ full in
$D$. Set $p=P\oplus e$. For $x=x^*\in PM_t(B)P$, the element
$x\oplus0_e$ is a norm limit of invertible self-adjoint elements
of $pM_{t+1}(B)p$.
\end{lemma}

\begin{proof}
By density, compression by $P$ and rescaling we may assume
that $x=\sum_{a=-w}^w f_a u^a$ has norm at most one, where
$w\ge1$ and the $f_a$ are constant on cosets of $M\Omega$ for
some power of two $M$. Let $k>w$ tend to
infinity through powers of two divisible by $M$. Take $N=k^2$,
$F=M_{t+1}(F_N)$ and $U=1_{t+1}\otimes u^N$.

We construct a projection which almost commutes with a
compression to one interval and is close to zero at the left
end and to the unit of the corner at the right end.
For $j=ak+b$, $0\le a,b<k$, take
$$
      d_j=\frac{a}{k-1},\qquad t_j=\frac{2b}{k-1}-1.
$$
Set
$$
 d=\sum_{j=0}^{N-1}d_j\chi_j p,\qquad
 X=x\oplus\sum_{j=0}^{N-1}t_j\chi_j e .
$$
The points $d_j+\ii t_j$ form a grid in $[0,1]+\ii[-1,1]$.
For $a_c=P\oplus ce$ with $0<c\le1$ we have
$\|a_cXa_c-(x\oplus0_e)\|\le c^2$.
Let $E_-$ and $E_+$ be the projections in $F$ onto the first
and last $w$ sites of each interval of length $N$, respectively.
They commute with $U$.

In the regular representation the $(i,j)$ entry of $x$ is
$\alpha^i(f_{i-j}(i))$, with $f_a=0$ for $|a|>w$. Then
$X_{i+N,j+N}=\alpha^N(X_{ij})$ and $X_{ij}=0$ for $|i-j|>w$.
Let $H,T\in F$ have initial blocks
$$
   H_0=(X_{ij})_{0\le i,j<N},\qquad
   T_0=(X_{i,j+N})_{0\le i,j<N}.
$$
The block from interval $h+1$ to interval $h$ is
$\alpha^{hN}(T_0)$, and nonadjacent intervals do not interact.
Consequently
\begin{equation}\label{blocks}
    X=H+TU^*+UT^*,\qquad H=H^*\in pFp,\quad T=E_+TE_- .
\end{equation}
Both $H$ and $T$ are contractions and $TU^*=pTU^*p$.

Set $G=pFp$ and $Z=d+\ii H$. The algebra $G$ has real rank zero
and stable rank one. Since $d_j=\lfloor j/k\rfloor/(k-1)$
and $w<k$, we have $|d_i-d_j|\le1/(k-1)$ if $|i-j|\le w$
in the initial block. There $[d,H]_{ij}=(d_i-d_j)H_{ij}$ and
$\|H_{ij}\|\le1$. Summing the norms of the $2w+1$ diagonals
gives $\|[d,H]\|\le(2w+1)/(k-1)$. We claim that
\begin{equation}\label{normal}
 \sup_{\lambda\in\C}\dist(Z-\lambda p,\GL_0(G))\longrightarrow0 .
\end{equation}

For $\lambda$ outside $[0,1]+\ii[-1,1]$ a scalar rotation of
$Z-\lambda p$ has strictly positive real part in $G$. Then
$Z-\lambda p\in\GL_0(G)$. For $\lambda$ in the rectangle choose
$j$ with $|d_j+\ii t_j-\lambda|\le 2/(k-1)$. The projection
$f=\chi_j(0_t\oplus e)$ reduces $Z$ and
$$
            (Z-\lambda p)f=(d_j+\ii t_j-\lambda)f .
$$
In the initial block of $F$ the sole nonzero entry of $f$ is
$\alpha^j(e)$, which is full in $D$. So $f$ is full
in $F$ and in $G=pFp$.

Given $\delta>0$, approximate the compression to $p-f$ of
$Z-\lambda p$ within $\delta$ by an invertible $y$ in
$(p-f)G(p-f)$. By Lemma~\ref{reduce}(ii) there is a unitary
$v\in fGf$ such that $y+f$ is joined to $p-f+v$ in $\GL(G)$.
Multiplying this path by $p-f+v^*$ connects $y+v^*$ to $p$.
Scaling $v^*$ by $\delta$ gives $y+\delta v^*\in\GL_0(G)$. Since
$f$ reduces $Z$, the norm of the error is the larger of the
two block norms, so at most $2/(k-1)+\delta$. This proves
\eqref{normal}.

Since $\|[Z,Z^*]\|=2\|[d,H]\|\to0$, the estimate of Kachkovskiy
and Safarov \cite[Theorem~1.1]{KS}, with constant independent
of $G$, gives commuting self-adjoint elements $d',H'\in G$ of
finite spectrum with $\|d'-d\|+\|H'-H\|\to0$. Take
$$
               R=\one_{[1/2,\infty)}(d'),\qquad S=p-R .
$$
Since $R$ commutes with $H'$, we have
$\|[R,H]\|\le2\|H-H'\|\to0$. The numbers $d_j$ are zero
on the first $k$ sites and one on the last $k$ sites. Then
$dE_-=0$ and $(p-d)E_+=0$. On $R$ and $S$ the compressions
of $d'$ and $p-d'$, respectively, are bounded below by
$1/2$. Their inverses in the corresponding nonzero corners
have norm at most two. Applying this to
$Rd'E_-=R(d'-d)E_-$ and $S(p-d')E_+=S(d-d')E_+$ gives
$$
          \|RE_-\|\le2\|d'-d\|,\qquad
          \|SE_+\|\le2\|d'-d\| .
$$

To include the terms joining consecutive intervals in
\eqref{blocks}, set
$$
 W=\begin{pmatrix} R\\ U^*S\end{pmatrix},\qquad
 W^*W=p,\qquad
 WW^*=\begin{pmatrix}R&0\\0&U^*SU\end{pmatrix}\in M_2(F).
$$
The algebra $W^*M_2(F)W$ has unit $p$ and real rank zero,
being isomorphic to the $WW^*$-corner of $M_2(F)$. As
$U^*HU\in F$, it contains
$$
 \begin{aligned}
 Y&=W^*\begin{pmatrix}H&T\\ T^*&U^*HU\end{pmatrix}W\\
  &=RHR+SHS+RTU^*S+SUT^*R .
 \end{aligned}
$$
Since $TU^*=pTU^*p$, we have
$TU^*-RTU^*S=STU^*+RTU^*R$. Also
$H-RHR-SHS=(R-S)[R,H]$. Using $T=E_+TE_-$ and
$E_-U^*=U^*E_-$, we obtain
$$
       \|X-Y\|\le\|[R,H]\|
          +2\|T\|\big(\|SE_+\|+\|RE_-\|\big)\longrightarrow0 .
$$
Choose an invertible self-adjoint $Y_0\in W^*M_2(F)W$
within $1/k$ of $Y$. Then $a_cY_0a_c$
is invertible and self-adjoint in the $p$-corner, and
$$
              \|a_cY_0a_c-(x\oplus0_e)\|\le\|Y_0-X\|+c^2 .
$$
Letting $k\to\infty$ and $c\downarrow0$ proves the assertion.
\end{proof}

\section{An extension by an AF algebra}\label{sec:lift}

We use the finite sections of the Cuntz algebra studied by
Roch \cite{Roch} to obtain a residually finite-dimensional
algebra with quotient $B$. On $\ell^2(\N_0)$ let
$S_i\xi_k=\xi_{2k+i}$, $i=0,1$, for the standard basis
$(\xi_k)_{k\ge0}$. Identify $\OO_2$ with $C^*(S_0,S_1)$
\cite{Cu}. Let $d_j$ be the projection onto the first $2^j$
basis vectors and set
$$
 H=C^*\big((d_j a d_j)_{j\ge1}:a\in\OO_2\big)
       \subset\prod_{j\ge1}M_{2^j},\qquad
 I_0=\bigoplus_{j\ge1}M_{2^j}.
$$
The strong limit map $\pi\colon H\to\OO_2$ is a surjective
$*$-homomorphism, since the generating sequences and their
adjoints converge strongly. Set $I=\ker\pi$. By
\cite[Proposition~3.6 and Corollary~4.7]{Roch}, $I_0\subset I$
and the kernel $I/I_0$ of the induced map is the ideal
$\mathcal J_2$ of \cite{Roch}. By \cite[Theorems~6.8 and~5.1]{Roch}
it is isomorphic to a corner of $\K\otimes M_{2^\infty}$. Then $I_0$ and $I/I_0$
are AF, and so is $I$ by Brown's extension theorem \cite{Brown}.

Choose a unital embedding $\iota\colon B\to\OO_2$ by
\cite[Theorem~2.8]{KP}. Set $L=\pi^{-1}(\iota(B))$ and
$\rho=\iota^{-1}\pi|_L$. We have a commutative diagram with
exact rows
$$
\begin{CD}
 0 @>>> I @>>> L @>{\rho}>> B @>>> 0\\
 @. @| @VVV @VV{\iota}V @.\\
 0 @>>> I @>>> H @>{\pi}>> \OO_2 @>>> 0 .
\end{CD}
$$
It follows that $L$ is separable, unital and nuclear \cite{BO}.
Let $\pi_j\colon L\to M_{2^j}$ be the restriction of the $j$-th
coordinate projection of the product. These representations separate
points. We use the same notation for their matrix amplifications
and for those of $\rho$.

We first establish the upper bound
\begin{equation}\label{srL}
                             \sr(L)\le2 .
\end{equation}
Since $\sr(C(\Omega,D))=1$, Rieffel's crossed product theorem
\cite[Theorem~7.1]{Ri} gives density in $B^2$ of columns
$T\xi$, where $\xi=(1,0)^{\rm t}$ and $T$ is a product of
elementary matrices over $B$. Given $z\in L^2$, approximate
$\rho(z)$ by such a column and lift the small difference to
$L^2$. Then, up to an arbitrarily small perturbation,
$\rho(z)=T\xi$. Lifting each elementary factor gives a product
$\widetilde T$ of elementary matrices over $L$ with
$\rho(\widetilde T)=T$. Then
$$
       \widetilde T^{-1}z=\begin{pmatrix}1_L+c\\ d\end{pmatrix},
                        \qquad c,d\in I .
$$
Since $I$ is AF, $1_L+c$ is a norm limit of invertibles in
$\C1_L+I$ \cite[Proposition~3.5]{Ri}. Replacing $1_L+c$ by
these invertibles and multiplying by $\widetilde T$ gives
columns in $\Lg_2(L)$ converging to $z$. This proves \eqref{srL}.

\begin{lemma}\label{lift}
Every full projection in $B$ lifts to a full projection in
$L$. Let $P\in M_t(L)$ be a projection with $R=\rho(P)\ne0$
and let $x=x^*\in PM_t(L)P$. If $\rho(x)$ is a norm limit
of invertible self-adjoint elements in $RM_t(B)R$, then $x$
has the same property in $PM_t(L)P$.
\end{lemma}

\begin{proof}
For a full projection $e\in B$, the algebra
$H_e=\rho^{-1}(\C e)$ is AF by \cite{Brown}. It generates
$L$ as an ideal, since it contains $I$ and its image is full.
Let $(r_j)$ be an increasing approximate identity of projections
in $H_e$. The ideals $\overline{Lr_jL}$, where the bar denotes
closed linear span, have dense union in $L$. Some such ideal
therefore contains an element within distance one of $1_L$,
so $r_j$ is full for all large $j$. Also $\rho(r_j)\to e$
in norm, since the images form an approximate identity for
$\C e$. Then $\rho(r_j)=e$ eventually.

By lifting a small self-adjoint perturbation, we may assume
that $b=\rho(x)$ is invertible in the $R$-corner. Lift
$-\frac12\log|b|$ to a self-adjoint $h\in PM_t(L)P$.
Forming exponentials in this unital corner gives
$\rho(e^hxe^h)=b|b|^{-1}$, a symmetry. The inverse image of
$C^*(R,b|b|^{-1})$ in the $P$-corner is AF by \cite{Brown},
since its quotient is finite dimensional and its kernel
$PM_t(I)P$ is AF. It therefore has real rank zero. Approximate
$e^hxe^h$ there by invertible self-adjoint elements $y$.
Then $e^{-h}ye^{-h}$ approximates $x$.
\end{proof}

\section{The simple inductive limit}\label{sec:limit}

We construct a unital inductive system starting with
$$
          A_0=L,\qquad P_0=1_L,\qquad s_0=1,\qquad e_0=\gamma(q).
$$
The projection $e_0$ is full in $D$ by \eqref{orbit}. Fix a
sequence $(j_n)_{n\ge1}$ in which every positive integer occurs
infinitely often, for example $1,1,2,1,2,3,\ldots$.

Suppose that $A_{n-1}=P_{n-1}M_{s_{n-1}}(L)P_{n-1}$ and
a full projection $e_{n-1}\in D$ have been chosen. Set
$$
 m_n=\rank\pi_{j_n}(P_{n-1}),\qquad
 \sigma_n(x)=\pi_{j_n}(x)|_{\ran\pi_{j_n}(P_{n-1})}
                       \quad(x\in A_{n-1}).
$$
The first diagonal entry of $P_{n-1}$ is $1_L$, so $m_n>0$.
We regard $\sigma_n$ as a unital representation into $M_{m_n}$.

Since $e_{n-1}$ is full, $e_{n-1}De_{n-1}$ has real rank zero
and no nonzero finite-dimensional representations. By
\cite[Proposition~5.7 and the remark following it]{PR} there
is a full $*$-homomorphism
$$
                 M_{m_n+1}\longrightarrow e_{n-1}De_{n-1}.
$$
Let $e_n$ be the image of a rank-one projection. Then $e_n$
is full in $D$ and
\begin{equation}\label{split}
                    e_n^{\oplus(m_n+1)}\precsim e_{n-1}.
\end{equation}
Since $D\subset B$ unitally, $e_n$ is full in $B$. Choose
a full lift $Q_n\in L$ of $e_n$ by Lemma~\ref{lift}. Set
$$
 \begin{aligned}
 s_n&=s_{n-1}+m_n, &P_n&=P_{n-1}\oplus Q_n^{\oplus m_n},\\
 A_n&=P_nM_{s_n}(L)P_n, &
 \varphi_n(x)&=
 \begin{pmatrix}x&0\\0&\sigma_n(x)\otimes Q_n\end{pmatrix}
                    \quad(x\in A_{n-1}).
 \end{aligned}
$$
Each $\varphi_n\colon A_{n-1}\to A_n$ is a unital embedding.
Set $R_n=\rho(P_n)$ and, for $n\ge1$, write
$$
          R_n=1_D\oplus r_n,\qquad
          r_n=\bigoplus_{i=1}^n e_i^{\oplus m_i}.
$$
With $r_0=0$, \eqref{split} gives
\begin{equation}\label{reserve}
    r_n\oplus e_n
       =r_{n-1}\oplus e_n^{\oplus(m_n+1)}
       \precsim r_{n-1}\oplus e_{n-1}
       \precsim\cdots\precsim e_0=\gamma(q).
\end{equation}
We take $A=\varinjlim(A_n,\varphi_n)$.

\begin{proof}[Proof of Theorem~\ref{thm:A}]
The algebra $A$ is separable, unital and nuclear. We identify
each $A_n$ with its image in $A$. For $n\ge1$, the first
diagonal projection $1_L\oplus0_{s_n-1}$ is full in $A_n$
and cuts out a copy of $L$. By Blackadar's full-corner inequality
\cite[Theorem~4.5]{BlC}, Rieffel's inductive limit estimate
\cite[Theorem~5.1]{Ri} and \eqref{srL},
\begin{equation}\label{upper}
          \sr(A)\le\liminf_n\sr(A_n)\le\sr(L)\le2 .
\end{equation}

For $\ell>n$ and $x\in A_n$, the first block of each
connecting map ensures that $\sigma_\ell(x)$ contains
$\pi_{j_\ell}(x)|_{\ran\pi_{j_\ell}(P_n)}$ as a summand.
Let $J$ be a nonzero closed ideal of $A$. Some $J\cap A_n$
is nonzero, since otherwise the quotient map would be isometric
on the dense union of the stages. Choose $0\ne x\in J\cap A_n$
and $j$ with $\pi_j(x)\ne0$. Take $\ell>n$ with $j_\ell=j$.
Then $\sigma_\ell(x)\ne0$. Multiplication in the last block
by matrix units tensored with $Q_\ell$ gives
$$
          0_{s_{\ell-1}}\oplus Q_\ell^{\oplus m_\ell}
                          \in J\cap A_\ell .
$$
This projection is full in $A_\ell$ since $Q_\ell$ is full
in $L$. Then $1_A\in J$, proving simplicity.

Extend the tracial state $\mathrm{tr}_{m_{n+1}}\circ\sigma_{n+1}$
of $A_n$ to a state of $A$, where $\mathrm{tr}_{m_{n+1}}$ is
the normalized matrix trace. Any weak$^*$
cluster point as $n\to\infty$ is tracial on the dense union
of the stages and hence on $A$. It is faithful by simplicity,
so $A$ is stably finite.

To prove $\rr(A)=0$, let $x=x^*\in A_n$ be noninvertible
and fix $\eps>0$. Some $\pi_j(x)|_{\ran\pi_j(P_n)}$ has an
eigenvalue $\lambda$ with $|\lambda|<\eps/2$, since otherwise
$x^2\ge(\eps/2)^2P_n$ by faithfulness of the product
representation. Choose $\ell>n$ with $j_\ell=j$. Then
$\lambda$ is an eigenvalue of $\sigma_\ell(x)$. Choose
$w\in\U(M_{m_\ell})$ diagonalizing this matrix with $\lambda$
last. For $W=P_{\ell-1}\oplus(w\otimes Q_\ell)\in\U(A_\ell)$,
$$
      WxW^*=\begin{pmatrix}y&0\\0&\lambda Q_\ell\end{pmatrix},
    \qquad
      x'=\begin{pmatrix}y&0\\0&0_{Q_\ell}\end{pmatrix},
    \qquad \|WxW^*-x'\|<\eps/2 .
$$
The unit of the corner containing $\rho(y)$ is
$R_{\ell-1}\oplus e_\ell^{\oplus(m_\ell-1)}$, a projection
over $D$. Since $e_\ell$ is full in $D$, Lemma~\ref{addzero}
applies to $\rho(x')=\rho(y)\oplus0_{e_\ell}$. Lemma~\ref{lift}
now gives an invertible self-adjoint element of $A_\ell$
within $\eps/2$ of $x'$. Conjugating back and using density
of the union gives $\rr(A)=0$.

Finally, let $a=1_D-q+quq$ as in Lemma~\ref{distance}. By the
construction of $L$ the sequence
$$
                x=\big(d_j\iota(a)d_j\big)_{j\ge1}\in A_0
$$
is a contraction with $\rho(x)=a$. Take $x_0=x$ and
$x_n=\varphi_n(x_{n-1})$. For $n\ge1$ we have
$$
     \rho(x_n)=a\oplus b_n,\qquad
     b_n=\bigoplus_{i=1}^n\big(\sigma_i(x_{i-1})\otimes e_i\big)
                            \in r_nM_{s_n-1}(D)r_n .
$$
Since $b_n$ is a contraction and $r_n\precsim\gamma(q)$ by
\eqref{reserve}, Lemma~\ref{distance} gives
$$
      1=\dist\big(\rho(x_n),\GL(R_nM_{s_n}(B)R_n)\big)
       \le\dist(x_n,\GL(A_n))\le1 .
$$
The union of the $\GL(A_n)$ is dense in $\GL(A)$ by spectral
permanence and openness of $\GL(A)$. Then
\mbox{$\dist(x,\GL(A))=1$}, so $\sr(A)>1$.
Combining this with \eqref{upper} gives \mbox{$\sr(A)=2$}.
\end{proof}

\section{Stable ranks of corners}\label{sec:corners}

Let $E$ be a simple unital $C^*$-algebra of real rank zero.
Write $V(E)$ for the monoid of Murray--von Neumann classes
of projections over $E$, and write $\mvn p$ for the class of
$p$. We use the algebraic order, so that $\mvn p\le\mvn q$
means $p\precsim q$. For $a=\mvn p\ne0$, $p\in M_l(E)$, set
$s(a)=\sr(pM_l(E)p)$. By Blackadar's full-corner inequality
\cite[Theorem~4.5]{BlC} and Rieffel's matrix formula
\cite[Theorem~6.1]{Ri},
\begin{equation}\label{rank}
   a\le b\ \Longrightarrow\ s(a)\ge s(b),\qquad
   s(ka)=1+\left\lceil\frac{s(a)-1}{k}\right\rceil
   \quad(a,b\ne0,\ k\ge1).
\end{equation}
If $\sr(E)<\infty$, every $s(a)$ is finite. Indeed, fullness
gives $\mvn{1_E}\le ma$ for some $m$, so $s(ma)\le\sr(E)$.

We use two consequences of real rank zero. Given $t\ne0$ in
$V(E)$, every class is a finite sum of classes dominated by $t$.
This follows from fullness and Zhang's Riesz decomposition
theorem \cite[Theorem~1.1]{Zh}, applied in a matrix algebra.
It follows that finitely many nonzero classes have a common
nonzero lower bound. Decompose the first into pieces dominated
by the second, retain a nonzero piece and continue.
If $E$ is infinite dimensional, it has no minimal projections
by simplicity. Every nonzero projection over $E$ then splits
into arbitrarily many nonzero projections by real rank zero.
Thus, given $a_1,\ldots,a_l\ne0$ and $m\ge1$, there is $t\ne0$
such that $mt\le a_i$ for every $i$, by taking a common lower
bound of all the pieces.

\begin{lemma}\label{interval}
Let $0\ne q\le p$ be projections in $E$ with
$2\le\sr(pEp)\le\sr(qEq)<\infty$. There is a chain of
projections from $p$ down to $q$ whose corners attain every
integer between these two stable ranks.
\end{lemma}

\begin{proof}
Set $a=\mvn q$ and $m=s(a)$. Since $\sr(pEp)\ge2$, $E$ is
infinite dimensional. Choose $t\ne0$ with $(m-1)t\le a$.
Write $\mvn{p-q}=d_1+\cdots+d_l$ with $d_i\le t$ and realize
this decomposition by orthogonal subprojections of $p-q$.
Adding these projections successively to $q$ gives classes
$b_0=a$, $b_i=b_{i-1}+d_i$ and $b_l=\mvn p$.
By \eqref{rank} the ranks decrease weakly from $m$ to $s(b_l)$.

Take $n=s(b_i)$. Since $(n-1)d_i\le(m-1)t\le b_{i-1}$,
we have $(n-1)b_i\le n b_{i-1}$. Then
$$
  1+\left\lceil\frac{s(b_{i-1})-1}{n}\right\rceil
  =s(nb_{i-1})\le s((n-1)b_i)
  =1+\left\lceil\frac{n-1}{n-1}\right\rceil=2 .
$$
So $n\le s(b_{i-1})\le n+1$. Reading the chain in reverse
order proves the assertion.
\end{proof}

For $x,y,d\in V(E)$ with $d\ne0$ and $n\in\N$, Warfield's
cancellation theorem \cite[Theorem~4.2]{JOPT} gives
\begin{equation}\label{warfield}
    x+d=y+d,\qquad nd\le x,\qquad s(d)\le n
                      \quad\Longrightarrow\quad x=y .
\end{equation}

\begin{proof}[Proof of Theorem~\ref{thm:B}]
Suppose $2\le n=\sr(E)<\infty$ and set $u=\mvn{1_E}$.
By \cite[Proposition~6.5.4]{Bl} we may choose a well-supported
element $h\in E\setminus\overline{\GL(E)}$. Then zero is not
an accumulation point of $\sigma(|h|)$ and $h=v|h|$ with
$v\in E$ a partial isometry. Set
$$
  a=\mvn{1-v^*v},\qquad b=\mvn{1-vv^*},\qquad z=\mvn{v^*v}.
$$
Then $a+z=b+z=u$ and $a\ne b$. Indeed, equivalence of the two
defect projections would extend $v$ to a unitary $w$, and
$w(|h|+\eps1)$ would converge to $h$ through invertibles.

If one of $a,b$ were zero, the other would be a nonzero class
$c$ with $u+c=u$. Fullness would give $u\le mc$ for some $m$,
whence $2u\le u+mc=u$, contrary to finite stable rank
\cite[Proposition~6.5]{Ri}. Then $a,b\ne0$.
Since $n\ge2$, $E$ is infinite dimensional. Choose $t\ne0$ with
$nt\le a,b$. Write $z=c_1+\cdots+c_l$ with $c_i\le t$.
Add these terms successively to $a$ and $b$ until equality first
holds. For the classes $x,y$ just before equality and the last
term $d$ added, we have
$$
   x\ne y,\qquad x+d=y+d,\qquad 0\ne d\le t,\qquad
   nd\le x,y\le u .
$$
Writing $x=d+x'$ and $y=d+y'$ and adding $x'$ and $y'$ in
turn to $x+d=y+d$ gives $2x=x+y=2y$.
Representatives of $x,y$ in $E$ give the asserted projections.

Since $x\ne y$, \eqref{warfield} gives $s(d)>n$. Represent
$d$ by a projection $q\le1_E$. Lemma~\ref{interval}
gives a subprojection of $1_E$ with corner of stable rank $n+1$.
It is proper, and its corner is again simple, unital and of
real rank zero. Starting with $E=A$ and repeating the argument
proves the theorem.
\end{proof}


\section*{AI Statement}
ChatGPT assisted with the development and exposition of the
construction, the formulation of proofs and the checking of
estimates and references.

\end{document}